\documentclass[11pt]{article}

\usepackage[a4paper,margin=1.2in]{geometry}
\usepackage{amsmath,amssymb,amsthm}
\usepackage{xcolor}
\usepackage{tikz}
\usetikzlibrary{positioning}

\usepackage[hidelinks]{hyperref}

\newtheorem{theorem}{Theorem}[section]
\newtheorem{proposition}[theorem]{Proposition}

\newtheorem{lemma}[theorem]{Lemma}

\newtheorem{corollary}[theorem]{Corollary}

\theoremstyle{definition}

\usepackage[normalem]{ulem}

\definecolor{darkorange}{rgb}{1.0, 0.55, 0.0}

\title{Vanishing Domination Ratios in Graph Covers}

\author{
{\normalsize Benjamin Baker\textsuperscript{1} \quad
Steffen Borgwardt\textsuperscript{2} \quad
Stephen G. Hartke\textsuperscript{2} \quad
Hyobeen Kim\textsuperscript{3}\thanks{Corresponding author. {\em E-mail}: \href{mailto:hbkim1029@jnu.ac.kr}{hbkim1029@jnu.ac.kr}.}} \\[0.8em]
{\small \textsuperscript{1}Auburn University, United States of America} \\
{\small \textsuperscript{2}University of Colorado Denver, United States of America} \\
{\small \textsuperscript{3}Chonnam National University, Republic of Korea}
}

\date{}

\begin{document}

\maketitle

\begin{abstract}
    We study the domination, total domination, and connected domination numbers of finite graph covers. For each parameter, we compare its value on a cover with its value on the base graph multiplied by the covering degree. In each case, we construct connected covers of connected regular graphs for which this ratio tends to zero. Thus no positive universal lower bound exists for any of the three ratios. All three constructions use the same family of Kneser graphs.

    To prove these results, we give integral criteria for efficient domination and efficient total domination in covers. For regular bases, these criteria determine the exact minimum normalized domination and total domination numbers over connected covers. For connected domination, we use connected spanning regular subgraphs of the base to construct covers with small connected dominating sets.
\end{abstract}



\section{Introduction}\label{sec:introduction}

    A natural question in domination theory is how the domination number changes under graph operations. For Cartesian products, Vizing's conjecture~\cite{BDGHHKR12} asserts that the domination number is at least the product of the domination numbers of the factors. Fink, Jacobson, Kinch, and Roberts~\cite{FJKR90} obtained sharp bounds on the number of edge deletions needed to increase the domination number. Haynes, Hedetniemi, and Hedetniemi~\cite{HHH2000} bounded the number of edge subdivisions needed for such an increase in terms of the degrees of adjacent vertices. Galby, Lima, and Ries~\cite{GLR21} proved that deciding whether contracting a single edge can decrease the domination number is NP-hard. They also considered vertex deletions and edge additions.
    
    Graph covers provide a setting for comparing local structure with global domination parameters. A covering projection preserves vertex degrees and maps the neighbors of each vertex bijectively onto those of its image. The global arrangement of edges can change while this local correspondence is preserved. 
    Annor~\cite{Annor27} studied bounds relating three domination parameters---the domination, total domination, and connected domination numbers---of a graph cover to those of its base graph. They also studied relations among these three parameters within a single graph~\cite{AnnorIneq26}. 
    
    In this paper, we investigate how small these three domination parameters can become in a cover relative to the covering degree times their values on the base graph. For each parameter, we construct connected covers of connected regular graphs for which this ratio tends to zero. Thus no positive universal lower bound exists for any of the three ratios. We first introduce the necessary notation and some preliminary observations in Section~\ref{subsec:notation} before summarizing our main contributions in Section~\ref{subsec:contributions}.

\subsection{Notation and Preliminaries}\label{subsec:notation}
    All graphs in this paper are finite, simple, and undirected. For a graph $G$, let $V(G)$ and $E(G)$ denote its vertex and edge sets. For $v\in V(G)$, the open and closed neighborhoods are $N_G(v)=\{u\in V(G):uv\in E(G)\}$ and $N_G[v]=N_G(v)\cup\{v\}$, respectively. For $S\subseteq V(G)$, let $G[S]$ denote the subgraph induced by $S$. A Hamiltonian cycle is a cycle containing every vertex of the graph.

    A set $D\subseteq V(G)$ is a {\em dominating set} if every vertex outside $D$ has a neighbor in $D$. It is a {\em total dominating set} if every vertex has a neighbor in $D$, and a {\em connected dominating set} if it is dominating and $G[D]$ is connected. The corresponding minimum cardinalities are the {\em domination number} $\gamma(G)$, the {\em total domination number} $\gamma_t(G)$, and the {\em connected domination number} $\gamma_c(G)$. We consider total domination only for graphs without isolated vertices and connected domination only for connected graphs.
    A dominating set $D$ is {\em efficient} if every vertex of $G$ lies in the closed neighborhood of exactly one vertex of $D$. Similarly, a total dominating set $D$ is {\em efficient} if every vertex of $G$ has exactly one neighbor in $D$.

\begin{figure}[htbp]
\centering

\tikzset{
  smallvert/.style={circle,draw=black,fill=black,thick,inner sep=0pt,minimum size=1.5mm},
  empty/.style={draw=none,fill=none,minimum size=0mm,inner sep=0pt}
}
\newcommand{\Vlabel}[4][.3cm]{\draw node[empty, #3 of = #2, node distance = #1] () {$#4$};}
\newcommand{\Vlabels}[2][.3cm]{\foreach \ver/\pos/\lab in {#2}{\Vlabel[#1]{\ver}{\pos}{\lab}}}

\begin{tikzpicture}[scale=.7, every path/.style={draw=black}, every node/.style={smallvert}]

\begin{scope}[shift={(0,0)},scale=.9] 
\node (O1) at ( 54:3.5) {};
\node (O2) at ( -18:3.5) {};
\node (O3) at (-90:3.5) {};
\node (O4) at (-162:3.5) {};
\node (O5) at (126:3.5) {};

\node (M1)  at ( 90:2.1) {};
\node (M2)  at ( 54:2.1) {};
\node (M3)  at ( 18:2.1) {};
\node (M4)  at (-18:2.1) {};
\node (M5)  at (-54:2.1) {};
\node (M6)  at (-90:2.1) {};
\node (M7)  at (-126:2.1) {};
\node (M8)  at (-162:2.1) {};
\node (M9)  at (162:2.1) {};
\node (M10) at (126:2.1) {};

\node (I1) at ( 90:1) {};
\node (I2) at ( 18:1) {};
\node (I3) at (-54:1) {};
\node (I4) at (-126:1) {};
\node (I5) at (162:1) {};

\draw (O1)--(O2)--(O3)--(O4)--(O5)--(O1);

\draw (O1)--(M2);
\draw (O2)--(M4);
\draw (O3)--(M6);
\draw (O4)--(M8);
\draw (O5)--(M10);

\draw (M1)--(M2)--(M3)--(M4)--(M5)--(M6)--(M7)--(M8)--(M9)--(M10)--(M1);

\draw (M1)--(I1);
\draw (M3)--(I2);
\draw (M5)--(I3);
\draw (M7)--(I4);
\draw (M9)--(I5);

\draw (I1)--(I2)--(I3)--(I4)--(I5)--(I1);
\Vlabels[3mm]{
O1/right/e',
O2/right/a',
O3/below/b',
O4/left/c',
O5/left/d',
M1/above/3,
M2/right/4',
M3/right/5,
M4/above right/1',
M5/right/2,
M6/below left/3',
M7/left/4,
M8/above left/5',
M9/left/1,
M10/left/2',
I1/right/b,
I2/below right/c,
I3/below left/d,
I4/left/e,
I5/above/a
}
\end{scope}

\begin{scope}[shift={(8,-.4)}] 
\node (1r) at ( 90:2.2) {};
\node (2r) at ( 18:2.2) {};
\node (3r) at (-54:2.2) {};
\node (4r) at (-126:2.2) {};
\node (5r) at (162:2.2) {};

\node (ar) at ( 90:1.0) {};
\node (br) at ( 18:1.0) {};
\node (cr) at (-54:1.0) {};
\node (dr) at (-126:1.0) {};
\node (er) at (162:1.0) {};

\draw (1r)--(2r)--(3r)--(4r)--(5r)--(1r);

\draw (1r)--(ar);
\draw (2r)--(br);
\draw (3r)--(cr);
\draw (4r)--(dr);
\draw (5r)--(er);

\draw (ar)--(cr)--(er)--(br)--(dr)--(ar);

\Vlabels[3mm]{
1r/above/2,
2r/right/3,
3r/below right/4,
4r/below left/5,
5r/left/1,
ar/above right/d,
br/below right/b,
cr/below/e,
dr/left/c,
er/above/a
}
\end{scope}

\begin{scope}[overlay]
\node[empty, anchor=north, yshift=-1pt] at (O3 |- current bounding box.south) {$G$};
\node[empty, anchor=north, yshift=-1pt] at (1r |- current bounding box.south) {$H$};
\end{scope}
\end{tikzpicture}
\caption{A 2-fold cover $G\to H$.}
\label{fig:dodecahedron-petersen-cover}
\end{figure}
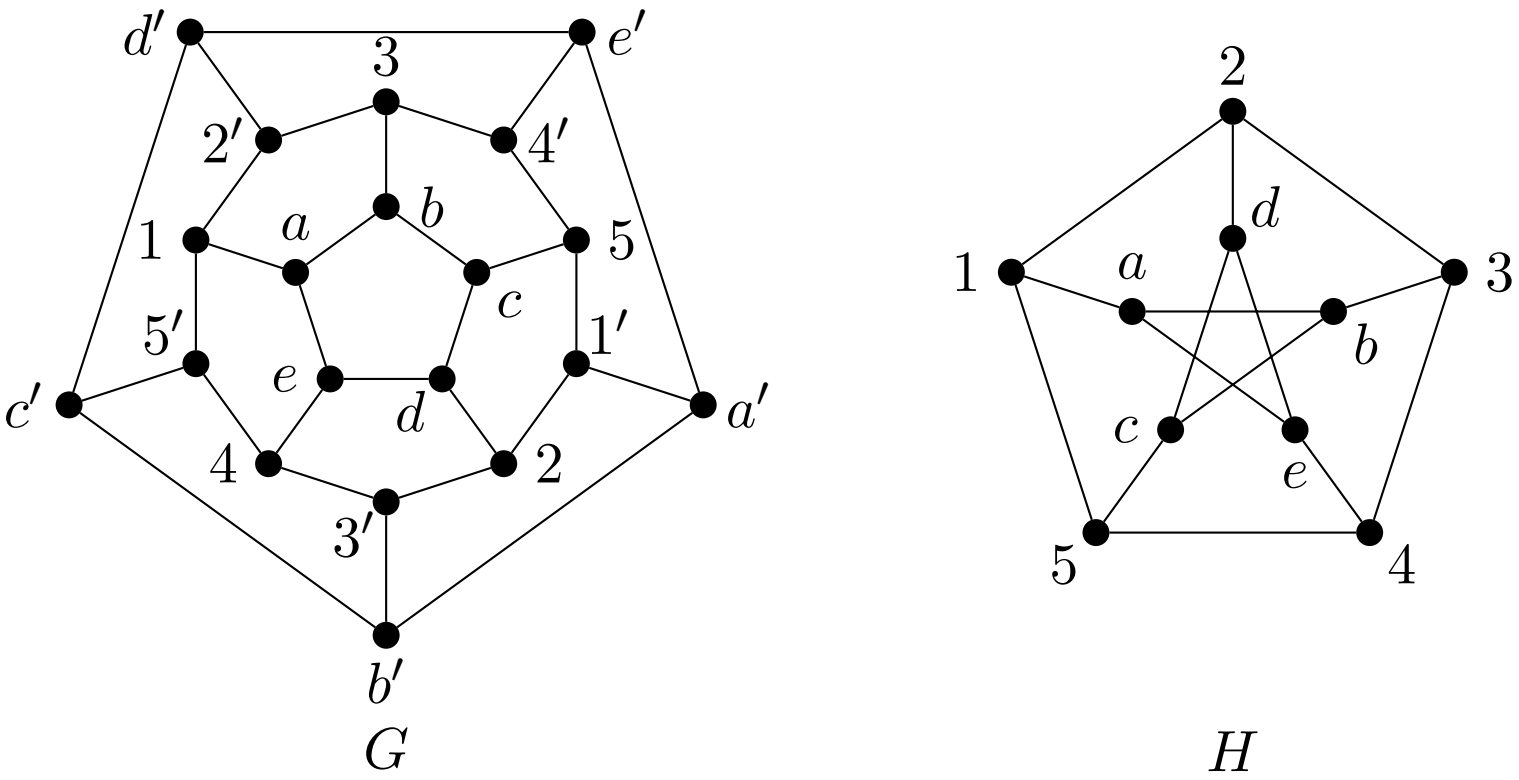

    A {\em covering projection} $\pi:G\to F$ is a surjection from $V(G)$ to $V(F)$ that maps $N_G(x)$ bijectively onto $N_F(\pi(x))$ for every $x\in V(G)$. For $v\in V(F)$, the set $\pi^{-1}(v)$ is called the {\em fiber} over $v$. The cover is {\em connected} if $G$ is connected. It is {\em $k$-fold}, or has {\em covering degree} $k$, if every fiber has size $k$. The lifts of each edge $uv\in E(F)$ form a perfect matching between the fibers over $u$ and $v$, so all fibers have the same size when $F$ is connected. Conversely, choosing such a matching over each edge between fibers of equal size defines a cover.
    Figure~\ref{fig:dodecahedron-petersen-cover} illustrates a 2-fold cover of the Petersen graph $H$ by the dodecahedral graph $G$ (see~\cite[Fig.~1]{Annor27}). For each label $x$ in $H$, the fiber over $x$ consists of the vertices labeled $x$ and $x'$ in $G$.

    If $G$ is a $k$-fold cover of a $d$-regular graph $F$, then $G$ is also $d$-regular and $|V(G)|=k|V(F)|$. The image of a dominating set of $G$ dominates $F$, and the inverse image of a dominating set of $F$ dominates $G$. Hence $\gamma(F)\leq\gamma(G)\leq k\gamma(F)$. The same argument gives $\gamma_t(F)\leq\gamma_t(G)\leq k\gamma_t(F)$ for graphs without isolated vertices. The inverse image of a connected dominating set need not be connected, and the analogous upper bound can fail~\cite{Annor27}.
    Finally, if $G$ is $d$-regular of order $n$, elementary neighborhood-counting bounds give $\gamma(G)\geq n/(d+1)$ and, for $d\geq1$, $\gamma_t(G)\geq n/d$. Equality holds in the first bound precisely when $G$ has an efficient dominating set, and in the second precisely when $G$ has an efficient total dominating set.
    
\subsection{Contributions}\label{subsec:contributions}
    For every $k$-fold cover $G\to F$, Annor~\cite{Annor27} proved lower bounds for $\gamma(G)/(k\gamma(F))$ in terms of the maximum degree of $F$, with stronger bounds for regular bases of degree 3, 4, or 5. The ratio compares the proportions of vertices needed to dominate the cover and the base. Annor conjectured that the ratio has a positive universal lower bound and suggested $3/5$ as a possible optimal value.\footnote{This conjecture is not included nor resolved in a later arXiv version~\cite{AnnorV3}.} Our main result shows that no such positive universal constant exists, even when both the base graph and the covering graph are connected.

\begin{theorem}\label{thm:intro-vanishing}
    For each $\rho\in\{\gamma,\gamma_t,\gamma_c\}$, there exist sequences of finite connected regular graphs $F_r$ and finite connected $k_r$-fold covers $G_r\to F_r$ such that
    \[
    \lim_{r\to\infty}\frac{\rho(G_r)}{k_r\rho(F_r)}=0.
    \]
\end{theorem}

    Every connected graph $G$ with at least two vertices satisfies $\gamma_t(G)\le 2\gamma(G)$ and $\gamma_c(G)\le 3\gamma(G)-2$ (see~\cite{AnnorIneq26}). Since $\gamma_t(F_r)$ and $\gamma_c(F_r)$ are both at least $\gamma(F_r)$, applying these bounds to $G_r$ shows that if the above ratio tends to zero for one of $\rho\in\{\gamma,\gamma_t,\gamma_c\}$, then it tends to zero for the other two as well. We give direct constructions in all three cases because they yield exact domination values and bounds on the covering degree. 
    
    The methods of these constructions vary according to the parameter. Theorems~\ref{thm:integral-criterion} and~\ref{thm:total-integral} give integral criteria for the possible numbers of vertices of an efficient dominating or efficient total dominating set in each fiber. For every finite connected $d$-regular graph $F$ of order $n$, with $d\geq 1$, we then show that
    \[
    \min_{G\to F}\frac{\gamma(G)}{k}=\frac{n}{d+1},
    \qquad
    \min_{G\to F}\frac{\gamma_t(G)}{k}=\frac{n}{d},
    \]
    where the minima are taken over all finite connected $k$-fold covers $G\to F$, with $k$ allowed to vary. The existence of covers attaining these minima also follows from a theorem of Angluin and Gardiner~\cite{AG81}, applied to $F$ and $K_{d+1}$ or $K_{d,d}$, respectively (see also~\cite{Chau25}). Corollaries~\ref{cor:regular-exact} and \ref{cor:regular-total} give minimizing connected covers of degree at most $d+1$ for domination and at most $2d$ for total domination. If $F$ has a perfect matching, the latter bound improves to $d$.

    For connected domination, suppose that a connected $d$-regular graph $F$ of order $n$ contains a connected spanning $s$-regular subgraph. Theorem~\ref{thm:connected-factor} gives a connected $(d+1-s)$-fold cover $G\to F$ with $\gamma_c(G)\leq n$. When the spanning subgraph is a Hamiltonian cycle and $d\ge4$, the resulting $(d-1)$-fold cover satisfies $\gamma_c(G)=n$ (Proposition~\ref{supp:hamiltonian-exact}).

    We apply these constructions to the Kneser graphs $F_r=KG(r^2+r,r)$ for $r\ge2$. These graphs have order $N_r=\binom{r^2+r}{r}$ and degree $d_r=\binom{r^2}{r}$. The facts that $\gamma(F_r)=r+1$ and $N_r/d_r\to e$ give the vanishing ratios for domination and total domination (Theorem~\ref{thm:kneser-counterexamples} and Corollary~\ref{cor:total-kneser}). Since each $F_r$ has a  Hamiltonian cycle~\cite{MMN23}, the connected domination construction gives the third vanishing ratio (Theorem~\ref{thm:connected-kneser}). 
    
    The remainder of the paper is organized as follows. Section~\ref{sec:domination} studies domination in graph covers, establishing an integral criterion for efficient domination, exact normalized bounds, and vanishing domination ratios. Section~\ref{sec:total} develops the corresponding results for total domination, including the additional conditions required for efficient total domination. Section~\ref{sec:connected} treats connected domination, using connected spanning regular subgraphs to construct covers with vanishing connected domination ratios.

\section{Domination}\label{sec:domination}
    We begin by studying efficient domination in graph covers. We give a system of integer equations characterizing how many vertices of an efficient dominating set can lie in each fiber. These equations determine the minimum normalized domination number over connected covers of regular graphs. We then apply the resulting corollary to Kneser graphs to obtain vanishing domination ratios.
    Recall that a dominating set $D$ is efficient if the closed neighborhoods $N_G[v]$, indexed by $v\in D$, partition $V(G)$. The following lemma is a basic consequence of this partition property.

\begin{lemma}\label{lem:efficient-minimum}
    Every efficient dominating set is a minimum dominating set.
\end{lemma}

\begin{proof}
    Let $D$ be an efficient dominating set in $G$, and let $S$ be any dominating set of $G$. Since $S$ dominates $G$, each closed neighborhood $N_G[v]$ with $v\in D$ contains a vertex of $S$. These neighborhoods are pairwise disjoint because $D$ is efficient, so they contain at least $|D|$ distinct vertices of $S$. Thus $|S|\geq |D|$.
\end{proof}

    Knor and Poto\v{c}nik~\cite{KP12} showed that the inverse image of an efficient dominating set under a covering projection is efficient. Chau~\cite{Chau25} gives the corresponding result for independent exact $r$-covers of regular generalized graphs. We include a short proof for completeness.

\begin{lemma}\label{lem:pullback-efficient}
    Let $\pi:G\to F$ be a $k$-fold covering projection. If $D\subseteq V(F)$ is an efficient dominating set of $F$, then $\pi^{-1}(D)$ is an efficient dominating set of $G$.
\end{lemma}

\begin{proof}
    Let $x\in V(G)$ and put $v=\pi(x)$. Since $D$ is an efficient dominating set of $F$, there is a unique vertex $u\in D$ such that $v\in N_F[u]$.
    If $u=v$, then $x\in\pi^{-1}(D)$. Otherwise, $u$ is a neighbor of $v$, and the covering property gives a unique neighbor $y\in N_G(x)$ with $\pi(y)=u$. In either case, $x$ is dominated by exactly one vertex of $\pi^{-1}(D)$. Hence $\pi^{-1}(D)$ is an efficient dominating set of $G$.
\end{proof}

\subsection{Efficient Domination in Covers}\label{subsec:efficient-covers}

    The preceding lemma lifts an efficient dominating set already present in the base graph. We now consider when a cover can admit an efficient dominating set without requiring one in the base.  
    
    Since large covers can be formed with large girth, we had originally investigated whether a regular graph $G$ with large enough girth has an efficient dominating set. However, Alon~\cite{Alon} constructed $d$-regular graphs on $n$ vertices with large girth whose domination numbers are $(1-o(1))(n\log d)/d$.  Thus, we need to use additional properties of the cover beyond large girth to prove it has an efficient dominating set. We do this by characterizing how many vertices of an efficient dominating set can lie in each fiber of a graph cover.

\begin{theorem}\label{thm:integral-criterion}
    Let $F$ be a finite connected graph, let $k$ be a positive integer, and fix nonnegative integers $(a_v)_{v\in V(F)}$. There is a $k$-fold cover $\pi\colon G\to F$ with an efficient dominating set $D$ satisfying $|D\cap\pi^{-1}(v)|=a_v$ for every $v\in V(F)$ if and only if
    \begin{equation}\label{eq:balance}
     a_v+\sum_{u\in N_F(v)}a_u=k
     \qquad\forall\, v\in V(F).
    \end{equation}
    Every connected component of such a cover is itself a cover of $F$ and inherits an efficient dominating set.
    
    Moreover, if \eqref{eq:balance} has a solution,
    \begin{equation}\label{eq:balanced-exact-minimum}
     \min\left\{
       \frac{\gamma(H)}{q}:H\to F\text{ is a finite connected $q$-fold cover}
     \right\}
     =\frac1k\sum_{v\in V(F)}a_v.
    \end{equation}
    In particular, the right-hand side is independent of the chosen solution of \eqref{eq:balance}.
\end{theorem}

\begin{proof}
    Suppose first that $D$ is an efficient dominating set that satisfies $a_v=|D\cap\pi^{-1}(v)|$ for each $v$. Fix $v\in V(F)$. Inside the fiber over $v$, the $a_v$ vertices of $D$ are dominated by themselves. For every neighbor $u$ of $v$, the lifted matching over $uv$ sends the $a_u$ vertices of $D$ in the fiber over $u$ to $a_u$ distinct vertices over $v$. Since $D$ is efficient, these sets partition the fiber over $v$, giving \eqref{eq:balance}.
    
    Conversely, suppose that the integers $a_v$ satisfy \eqref{eq:balance}. For each $v$, take a fiber $P_v$ of size $k$ and choose $D_v\subseteq P_v$ of size $a_v$. Partition $P_v\setminus D_v$ into sets indexed by the neighbors $u$ of $v$, giving the set indexed by $u$ size $a_u$. This is possible because $|P_v\setminus D_v|=k-a_v=\sum_{u\in N_F(v)}a_u$.
    Over a base edge $uv$, match $D_u$ to the set indexed by $u$ in $P_v\setminus D_v$, and match the set indexed by $v$ in $P_u\setminus D_u$ to $D_v$. The unmatched portions on both sides have size $k-a_u-a_v$ and may be matched arbitrarily. Repeating this over every edge defines a $k$-fold cover. The set $D=\bigcup_vD_v$ is independent, and every vertex outside $D$ has exactly one neighbor in $D$. Hence $D$ is efficient.

    If $H$ is a component of a cover of a connected graph, then a lifted matching over any base edge restricts to a bijection between the intersections of $H$ with the two fibers. Connectivity of $F$ implies that all these intersections have the same positive size, say $q$. Thus $H\to F$ is a connected $q$-fold cover. The unique member of $D$ that dominates a vertex of $H$ lies in the same component, so $D\cap V(H)$ remains efficient.
    
    It remains to establish the exact minimum
    in \eqref{eq:balanced-exact-minimum}. Give each lifted vertex over $v$ the integer weight $a_v$. The total weight of a $q$-fold cover is $q\sum_va_v$, while \eqref{eq:balance} and local bijectivity imply that every closed neighborhood has weight $k$. If $S$ dominates a connected $q$-fold cover $H\to F$, then nonnegativity of the weights and the covering by the closed neighborhoods centered at $S$ give $q\sum_va_v\leq k|S|$. Therefore $\gamma(H)/q\geq(1/k)\sum_va_v$.
    For every component of the constructed cover, the closed neighborhoods of the inherited efficient set form a partition. The same weighted count is then an equality, so the normalized domination number of that component is $(1/k)\sum_v a_v$. This proves \eqref{eq:balanced-exact-minimum}, and also shows that its value does not depend on the solution used to obtain it.
\end{proof}

For regular base graphs, the system of equations~\eqref{eq:balance} admits a particularly simple solution, yielding an exact expression for the minimum normalized domination number over connected covers.

\begin{corollary}\label{cor:regular-exact}
    Let $F$ be a finite connected $d$-regular graph of order $n$, where $d\geq1$. Then
    \[
     \min_{G\to F}\frac{\gamma(G)}{k}=\frac{n}{d+1},
     \qquad
     \min_{G\to F}\frac{\gamma(G)}{k\gamma(F)}
     =\frac{n}{(d+1)\gamma(F)},
    \]
    where both minima range over finite connected $k$-fold covers and the degree $k$ is allowed to vary. A minimizing connected cover exists with degree at most $d+1$.
\end{corollary}

\begin{proof}
    Take $k=d+1$ and $a_v=1$ for every $v\in V(F)$. Then $a_v+\sum_{u\in N_F(v)}a_u=d+1=k$. Thus Theorem~\ref{thm:integral-criterion} gives the first equality. The second follows by dividing by $\gamma(F)$. A connected component of the constructed cover attains both minima and has covering degree at most $d+1$.
\end{proof}

\subsection{Vanishing Domination Ratios}\label{subsec:Kneser}
    We now apply Corollary~\ref{cor:regular-exact} to Kneser graphs to obtain connected covers with vanishing domination ratios. The vertices of $KG(n,r)$ are the $r$-element subsets of a set of size $n$, with adjacency given by disjointness. For $n\geq2r$, this graph has $\binom{n}{r}$ vertices and is $\binom{n-r}{r}$-regular. The Petersen graph shown in Figure~\ref{fig:dodecahedron-petersen-cover} is the Kneser graph $KG(5,2)$. For related work on domination, see~\cite{BDCS12}. The domination formula in the following proposition appears in~\cite{Gorodezky07,OSX15}. We include a proof for completeness.

\begin{proposition}\label{prop:kneser-gamma}
    If $r\geq2$ and $n\geq r^2+r$, then $KG(n,r)$ is connected and $\gamma(KG(n,r))=r+1$.
\end{proposition}

\begin{proof}
    Choose $r+1$ pairwise disjoint $r$-sets. Every $r$-set not among those chosen is disjoint from at least one of them. Hence these vertices form a dominating set, and $\gamma(KG(n,r))\leq r+1$.

    Let $A_1,\ldots,A_t$ be at most $r$ selected $r$-sets. We construct an $r$-set $X$, different from every $A_i$, that meets them all. If $t<r$, choose one point from each $A_i$, add a point outside their union, and extend to an $r$-set. If $t=r$ and two of the sets meet, use one common point for that pair, one point from each remaining set, add a point outside the union, and extend to an $r$-set. If the $r$ sets are pairwise disjoint, choose one point from each; the resulting transversal differs from every $A_i$ because $r\geq2$. In all cases $X$ is neither selected nor adjacent to a selected vertex. Hence $\gamma(KG(n,r))\geq r+1$.
    Finally, $n\geq r^2+r\geq3r$. Any two $r$-sets have an $r$-set disjoint from their union, so they have a common neighbor. Hence, the graph is connected.
\end{proof}

    We now specialize to the Kneser family used in Theorem~\ref{thm:intro-vanishing}. For each integer $r\geq2$, let $F_r=KG(r^2+r,r)$, $N_r=\binom{r^2+r}{r}$, and $d_r=\binom{r^2}{r}$. By Proposition~\ref{prop:kneser-gamma}, the graph $F_r$ is connected and $d_r$-regular, with $\gamma(F_r)=r+1$.

\begin{theorem}\label{thm:kneser-counterexamples}
    For every integer $r\geq2$, there exists a connected $k_r$-fold cover $G_r\to F_r$, with $k_r\le d_r+1$, such that
    \begin{equation}\label{eq:kneser-ratio}
    \frac{\gamma(G_r)}{k_r\gamma(F_r)}
    =\frac{N_r}{(d_r+1)(r+1)}
    \sim\frac{e}{r+1}.
    \end{equation}
    In particular, these ratios tend to zero as $r\to\infty$.
\end{theorem}

\begin{proof}
    Corollary~\ref{cor:regular-exact} gives a connected $k_r$-fold cover $G_r\to F_r$ with $k_r\le d_r+1$ and $\gamma(G_r)/k_r=N_r/(d_r+1)$. Dividing by $\gamma(F_r)=r+1$ proves the equality in \eqref{eq:kneser-ratio}. Moreover,
    \[
     \frac{N_r}{d_r}
     =\prod_{i=0}^{r-1}\left(1+\frac{r}{r^2-i}\right).
    \]
    If $x_i=r/(r^2-i)$, then
    \[
     1\leq\sum_{i=0}^{r-1}x_i
     \leq\frac{r^2}{r^2-r+1}\longrightarrow1,
     \qquad
     \sum_{i=0}^{r-1}x_i^2
     \leq\left(\max_i x_i\right)\sum_i x_i\longrightarrow0.
    \]
    Thus $\sum_i\log(1+x_i)=\sum_i x_i+O(\sum_i x_i^2)\to1$, and $N_r/d_r\to e$. Since $d_r\to\infty$, \eqref{eq:kneser-ratio} follows.
\end{proof}

\section{Total Domination}\label{sec:total}
    We next consider total domination in graph covers. As in Section~\ref{sec:domination}, we give a system of integer equations characterizing how many vertices of an efficient total dominating set can lie in each fiber. We use this criterion to determine the minimum normalized total domination number over connected covers of regular graphs and apply the result to Kneser graphs to obtain vanishing total domination ratios.
    
    Recall that a total dominating set $D$ is efficient if every vertex has exactly one neighbor in $D$, or equivalently, if the open neighborhoods $N_G(v)$, indexed by $v\in D$, partition $V(G)$. In particular, every vertex of $D$ has exactly one neighbor in $D$, so the edges of $G[D]$ form a perfect matching on $D$. The second condition below records how many edges of this matching project to each base edge.

\begin{theorem}\label{thm:total-integral}
    Let $F$ be a finite connected graph with at least two vertices, let $k$ be a positive integer, and fix nonnegative integers $(a_v)_{v\in V(F)}$. There is a $k$-fold cover $\pi\colon G\to F$ with an efficient total dominating set $D$ satisfying $|D\cap\pi^{-1}(v)|=a_v$ for every $v\in V(F)$ if and only if there are nonnegative integers $(b_e)_{e\in E(F)}$ such that
    \begin{align}
     \sum_{u\in N_F(v)}a_u=k
     &\qquad \forall\, v\in V(F), \label{eq:total-balance}\\
     \sum_{e:v\in e}b_e=a_v
     &\qquad \forall\, v\in V(F). \label{eq:total-edge-balance}
    \end{align}
    Every connected component of such a cover is itself a cover of $F$ and inherits an efficient total dominating set.
    
    Moreover, if  $(a_v)$ and $(b_e)$ satisfy \eqref{eq:total-balance} and \eqref{eq:total-edge-balance},
    \begin{equation}\label{eq:total-exact}
     \min\left\{
       \frac{\gamma_t(H)}q:
       H\to F\text{ is a finite connected $q$-fold cover}
     \right\}
     =\frac1k\sum_{v\in V(F)}a_v.
    \end{equation}
\end{theorem}

\begin{proof}
    Suppose first that $D$ is an efficient total dominating set that satisfies $a_v=|D\cap\pi^{-1}(v)|$ for each $v$. Fix $v\in V(F)$. Every vertex in the fiber over $v$ has exactly one neighbor in $D$. For each neighbor $u$ of $v$, the lifted matching over $uv$ sends the $a_u$ vertices of $D\cap\pi^{-1}(u)$ to $a_u$ vertices over $v$, and efficiency implies that these images partition the fiber over $v$. Hence \eqref{eq:total-balance} holds.
    For an edge $e=uv$, let $b_e$ be the number of lifted edges over $e$ whose endpoints belong to $D$. Every vertex of $D\cap\pi^{-1}(v)$ has exactly one neighbor in $D$, so the fiber over $v$ is incident to $a_v$ of these edges. Therefore \eqref{eq:total-edge-balance} holds.

    Conversely, assume \eqref{eq:total-balance} and \eqref{eq:total-edge-balance} hold. Since every vertex has a neighbor, \eqref{eq:total-balance} implies $a_v\le k$ for every $v$. Also, \eqref{eq:total-edge-balance} implies $b_{uv}\le \min \{a_u,a_v\}$ for every edge $uv$. For each $v$, take a $k$-element fiber $P_v$ and choose $D_v\subseteq P_v$ of size $a_v$. We partition $P_v$ into cells $C_{v,u}$ indexed by $u\in N_F(v)$ so that
    \begin{equation}\label{eq:total-cells}
     |C_{v,u}|=a_u,
     \qquad
     |C_{v,u}\cap D_v|=b_{uv}.
    \end{equation}
    Indeed, the required numbers of vertices in $D_v$ sum to $\sum_{u\in N_F(v)}b_{uv}=a_v$, while the required numbers of vertices outside $D_v$ sum to $\sum_{u\in N_F(v)}(a_u-b_{uv})=k-a_v$. Thus the cells may be formed by partitioning $D_v$ and its complement separately.

    Now fix a base edge $uv$. We choose a perfect matching from $P_u$ to $P_v$ that simultaneously maps $D_u$ onto $C_{v,u}$ and $C_{u,v}$ onto $D_v$.
    This is possible because
    \[
     |D_u|=|C_{v,u}|=a_u,
     \qquad
     |C_{u,v}|=|D_v|=a_v,
    \]
    and the two relevant intersections have the common size
    \[
     |D_u\cap C_{u,v}|=b_{uv}=|C_{v,u}\cap D_v|.
    \]
    More explicitly, match $D_u\cap C_{u,v}$ with $C_{v,u}\cap D_v$ and $D_u\setminus C_{u,v}$ with $C_{v,u}\setminus D_v$. Match $C_{u,v}\setminus D_u$ with $D_v\setminus C_{v,u}$ and $P_u\setminus(D_u\cup C_{u,v})$ with $P_v\setminus(C_{v,u}\cup D_v)$. The respective common sizes are $b_{uv},a_u-b_{uv},a_v-b_{uv}$, and $k-a_u-a_v+b_{uv}$. The last size is nonnegative because $a_v-b_{uv}=|C_{u,v}\setminus D_u|\le k-a_u$. Doing this independently over every edge of $F$ defines a $k$-fold cover.

    Let $D=\bigcup_vD_v$. A vertex of $P_v$ has a neighbor in $D_u$ if and only if it lies in $C_{v,u}$, and that neighbor is unique. Since the cells partition $P_v$, every vertex of the cover has exactly one neighbor in $D$. Hence $D$ is an efficient total dominating set.

    As in Theorem~\ref{thm:integral-criterion}, every component covers all of $F$ and inherits efficiency. To prove the exact minimum, let $H$ be any connected $q$-fold cover of $F$. For each $v\in V(F)$, give each vertex of the fiber over $v$ weight $a_v$. By \eqref{eq:total-balance}, the open neighborhood of every vertex of $H$ has total weight $k$. If $S$ is any total dominating set of $H$, then the open neighborhoods centered at $S$ cover $V(H)$. Comparing the total weight of $V(H)$ with the weight of these neighborhoods yields
    \[
     q\sum_va_v\le k|S|.
    \]
    Therefore $\gamma_t(H)/q\ge (1/k)\sum_va_v$. In each component of the constructed cover, the neighborhoods centered at the inherited efficient set partition the vertex set of the component, so the same count gives equality.
\end{proof}

    Condition \eqref{eq:total-edge-balance} cannot be omitted even when \eqref{eq:total-balance} holds. For example, let $F=C_3$, $a_v=1$ for every vertex, and $k=2$. Then \eqref{eq:total-balance} is satisfied, but no efficient total dominating set in a $k$-fold cover of $F$ can contain exactly one vertex in each fiber. The induced subgraph on the three selected vertices would have to be $1$-regular, which is impossible. Equivalently, there are no nonnegative integers $b_e$ satisfying \eqref{eq:total-edge-balance}.

\begin{corollary}\label{cor:regular-total}
    Let $F$ be a finite connected $d$-regular graph of order $n$, where $d\ge1$. Then
    \begin{equation}\label{eq:regular-total-exact}
     \min\left\{
       \frac{\gamma_t(G)}k:
       G\to F\text{ is a finite connected $k$-fold cover}
     \right\}
     =\frac nd.
    \end{equation}
    A minimizing connected cover exists with degree at most $2d$. If $F$ has a perfect matching, a minimizing connected cover exists with degree at most $d$.
\end{corollary}

\begin{proof}
    Consider the canonical double cover of $F$ (see~\cite{Pisanski18}). It has vertex set $V(F)\times \{0,1\}$ and edges $(u,0)(v,1)$ and $(v,0)(u,1)$ for each $uv\in E(F)$. It is $d$-regular and bipartite, so Hall's theorem gives a perfect matching. For each $e\in E(F)$, let $b_e$ be the number of edges of this matching that project to $e$. Each vertex of $F$ has two lifts, each incident with one matching edge, so $\sum_{e:v\in e}b_e=2$ for every $v\in V(F)$.
    
    Take $a_v=2$ for every $v\in V(F)$, and $k=2d$. Then $\sum_{u\in N_F(v)} a_u=2d=k$ and $\sum_{e:v\in e}b_e=a_v$. Since $\sum_v a_v=2n$, Theorem~\ref{thm:total-integral} gives the minimum $n/d$. A connected component of the constructed cover attains this value and has covering degree at most $2d$.
    
    If $M$ is a perfect matching of $F$, instead take $a_v=1$, $k=d$, and let $b_e$ be the indicator of $M$. Then again \eqref{eq:total-balance} and \eqref{eq:total-edge-balance} hold, and a connected minimizing component has degree at most $d$.
\end{proof}

    For the Kneser family, the equality $\gamma_t(F_r)=r+1$ appears in~\cite{Gorodezky07}. It also follows from Proposition~\ref{prop:kneser-gamma}. The $r+1$ pairwise disjoint $r$-sets form a dominating clique and hence a total dominating set, while $\gamma_t(F_r)\ge \gamma(F_r)=r+1$.

\begin{corollary}\label{cor:total-kneser}
     For every integer $r\geq2$, there is a connected $k_r$-fold cover $G_r\to F_r$, with $k_r\le 2d_r$, such that
    \[
    \frac{\gamma_t(G_r)}{k_r\gamma_t(F_r)}
    =\frac{N_r}{d_r(r+1)}
    \sim\frac{e}{r+1}.
    \]
    In particular, these ratios tend to zero as $r\to \infty$.
\end{corollary}

\begin{proof}
    By Corollary~\ref{cor:regular-total}, we may choose a connected cover $G_r\to F_r$ of degree $k_r\leq 2d_r$ with $\gamma_t(G_r)/k_r=N_r/d_r$. Dividing by $\gamma_t(F_r)=r+1$ gives the equality. The asymptotic relation follows from $N_r/d_r\to e$, proved in Section~\ref{subsec:Kneser}.
\end{proof}

\section{Connected Domination}\label{sec:connected}

    We now turn to connected domination. Lifting a connected dominating set from the base graph  need not preserve connectedness. We therefore construct covers in which a connected dominating set is built directly from a connected spanning regular subgraph of the base graph. We then apply the construction to the same family of Kneser graphs as in the preceding two sections.

\begin{theorem}\label{thm:connected-factor}
    Let $F$ be a finite connected $d$-regular graph of order $n$ containing a connected spanning $s$-regular subgraph $H$. Then there exists a connected $(d+1-s)$-fold cover $G\to F$ such that $\gamma_c(G)\leq n$.
\end{theorem}

\begin{proof}
    Let $0$ be a symbol not in $V(F)$. For each $v\in V(F)$, define the fiber $P_v=\{(v,0)\}\cup\{(v,u):u\in N_F(v)\setminus N_H(v)\}$. Since $H$ is a spanning $s$-regular subgraph of $F$, each fiber has size $d+1-s$.

    We construct the cover by specifying a perfect matching between the fibers over each edge of $F$. For an edge $uv\in E(F)\setminus E(H)$, prescribe the two matching edges
    \[
    (u,0)(v,u)\qquad\text{and}\qquad(u,v)(v,0).
    \]
    Match the remaining $d-s-1$ vertices of $P_u$ bijectively with the remaining $d-s-1$ vertices of $P_v$. For an edge $uv\in E(H)$, prescribe the matching edge $(u,0)(v,0)$ and match the remaining $d-s$ vertices of $P_u$ bijectively with the remaining $d-s$ vertices of $P_v$. Choosing these matchings independently over all edges defines a $(d+1-s)$-fold cover $G\to F$.

    Now consider the set $D_0=\{(v,0):v\in V(F)\}$. By construction, the edges between vertices of $D_0$ correspond precisely to the edges of $H$. Thus $G[D_0]$ is isomorphic to $H$ and is connected. Moreover, every vertex outside $D_0$ has the form $(v,u)$ for some $u\in N_F(v)\setminus N_H(v)$ and is adjacent to $(u,0)\in D_0$ by one of the prescribed matching edges. It follows that $G$ is connected and $D_0$ is a connected dominating set of $G$. Hence $\gamma_c(G)\leq |D_0|=n$.
\end{proof}

\begin{proposition}\label{supp:hamiltonian-exact}
    Let $F$ be a connected Hamiltonian $d$-regular graph of order $n$, where $d\ge4$. If $G\to F$ is the $(d-1)$-fold cover obtained from a Hamiltonian cycle by Theorem~\ref{thm:connected-factor}, then $\gamma_c(G)=n$.
\end{proposition}

\begin{proof}
    We use the standard bound $\gamma_c(G)\ge(|V(G)|-2)/(d-1)$ for connected $d$-regular graphs with $d\ge2$. We recall the counting argument from~\cite{BEFKL19}. If $D$ is a connected dominating set, then $|E(G[D])|\ge|D|-1$, and every vertex outside $D$ has a neighbor in $D$. Hence
    \[
        |V(G)|-|D|\le d|D|-2|E(G[D])|\le(d-2)|D|+2,
    \]
    which gives the bound.

    The construction gives $\gamma_c(G)\le n$ and $|V(G)|=(d-1)n$. The lower bound  therefore gives $\gamma_c(G)\ge n-2/(d-1)>n-1$. Since $\gamma_c(G)$ is an integer, $\gamma_c(G)=n$.
\end{proof}

    Merino, M\"utze, and Namrata~\cite{MMN23} proved that $KG(n,r)$ is Hamiltonian whenever $n\geq 2r+1$, with the exception of $KG(5,2)$. In particular, each graph $F_r$ defined in Section~\ref{subsec:Kneser} contains a Hamiltonian cycle.

\begin{theorem}\label{thm:connected-kneser}
    For every integer $r\geq2$, there exists a connected $(d_r-1)$-fold cover $G_r\to F_r$ such that $\gamma_c(G_r)=N_r$ and     \begin{equation}\label{eq:connected-kneser-ratio}
    \frac{\gamma_c(G_r)}{(d_r-1)\gamma_c(F_r)}
    = \frac{N_r}{(d_r-1)(r+1)}
    \sim \frac{e}{r+1}.
    \end{equation}
    In particular, these ratios tend to zero as $r\to\infty$.
\end{theorem}

\begin{proof}
    Applying Theorem~\ref{thm:connected-factor} to a Hamiltonian cycle in $F_r$ with $s=2$ gives a connected $(d_r-1)$-fold cover $G_r\to F_r$ with a connected dominating set of size $N_r$. Since $d_r\ge6$, Proposition~\ref{supp:hamiltonian-exact} gives $\gamma_c(G_r)=N_r$. The $r+1$ pairwise disjoint $r$-sets used in Proposition~\ref{prop:kneser-gamma} form a dominating clique in $F_r$, so $\gamma_c(F_r)\le r+1$. Together with $\gamma_c(F_r)\ge \gamma(F_r)=r+1$, this gives $\gamma_c(F_r)=r+1$ and proves the equality in \eqref{eq:connected-kneser-ratio}. The asymptotic relation follows from $N_r/d_r\to e$ and $d_r\to\infty$, as shown in the proof of Theorem~\ref{thm:kneser-counterexamples}.
\end{proof}

\medskip
\noindent {\bf Acknowledgments.} 
This project was initiated at the Graduate Research Workshop in Combinatorics (GRWC), held at Iowa State University in 2026. The workshop was supported by the Combinatorics Foundation and the National Science Foundation (grant DMS-2152490). 
We thank Ralihe Villagrán and Lisa Cenek for helpful and insightful discussions at the workshop.
\\\\
\noindent {\bf Funding.}
Kim was supported by a grant (RS-2025-00558178) funded by the Ministry of Science and ICT (MSIT) of the Korean
government. The work of Borgwardt was supported by the Air Force Office of Scientific Research under grant award number FA9550-24-1-0240.\\\\
\noindent {\bf Declaration of generative AI and AI-assisted technologies in the research and manuscript preparation process.} A version of ChatGPT Edu (OpenAI, GPT-5.6 and later GPT-6) 
was used to support language editing, text refinement, and manuscript organization. 

During the GRWC in-person collaboration on the topic, GPT-5.6 was used to support exploratory research. Two counterexamples to the conjectured lower bound of $3/5$ for the ratio $\gamma(G)/(k\gamma(F))$ were found independently both by the authors and by GPT-5.6. With guided prompting by the authors, GPT-5.6 later identified the family of Kneser graphs as a possible tool for a general argument toward vanishing domination ratios. The authors completed the arguments for domination and extended them to total and connected domination. All AI-assisted content was carefully reviewed, critically assessed, and revised as necessary by the authors, who take full responsibility for the final manuscript.

\bibliographystyle{plain}

\end{document}